\documentclass[a4paper,11pt]{article}
\usepackage[a4paper,margin=22mm]{geometry}
\usepackage{amsmath,amssymb,booktabs,tabularx,array,microtype,float,needspace,titlesec}
\usepackage[hidelinks]{hyperref}
\newcommand{\ReportTitleLead}{Route Enumeration and String Removal Search}
\newcommand{\ReportTitleTail}{for Integrated Passenger and Parcel Transportation}
\newcommand{\ReportTitle}{\ReportTitleLead\space\ReportTitleTail}
\newcommand{\ReportAuthors}{Pham Quang Minh, Dao Van Duc, and Nguyen Quoc Khanh}
\newcommand{\ReportAffiliation}{University of Engineering and Technology, Vietnam National University, Hanoi}
\newcommand{\ReportTeam}{S4T2A8}

\hypersetup{pdftitle={\ReportTitle},pdfauthor={\ReportAuthors},
  pdfsubject={SOICT 2026 Competition, Round 2}}
\titlespacing*{\section}{0pt}{2.2ex plus .3ex minus .2ex}{0.9ex}
\titlespacing*{\subsection}{0pt}{2ex plus .2ex minus .1ex}{0.7ex}
\newcommand{\algstep}[3]{#1&\hspace*{#2em}#3\\}
\newenvironment{algblock}[2]{%
  \par\addvspace{6pt}\noindent\begin{minipage}{\linewidth}\small
  \textbf{Algorithm #1}\enspace #2\par\vspace{2pt}
  \setlength{\tabcolsep}{4pt}
  \begin{tabular}{@{}>{\raggedleft\arraybackslash}p{1.5em}>{\raggedright\arraybackslash}p{\dimexpr\linewidth-1.5em-8pt\relax}@{}}\toprule
}{\bottomrule\end{tabular}\end{minipage}\par\addvspace{5pt}}

\begin{document}
\begin{center}
  {\LARGE\bfseries \ReportTitleLead\\[2pt]\ReportTitleTail\par}
  \vspace{6pt}
  {\ReportAuthors\par}
  \vspace{3pt}
  {\small\ReportAffiliation\par}
  \vspace{3pt}
  {\small Team \ReportTeam, SOICT 2026 Competition (Round 2)\par}
\end{center}
\vspace{1pt}

\begin{abstract}
Serving an additional passenger or parcel request can reduce net benefit, so taxis may remain idle and requests may be left unserved. We represent each direct passenger trip as one event, enumerate feasible per-taxi routes when tractable, and select compatible routes through set packing. Complete enumeration and a valid upper bound equal to the best feasible benefit can certify optimality. Otherwise, retained routes support adaptive large neighborhood search (ALNS) and slack induction by string removals (SISR). The heuristic phases modify served requests and route order, recombine archived routes, and periodically reassign fixed routes to taxis. They preserve a feasible incumbent without claiming global optimality.
\end{abstract}

\section{Introduction}
An additional request can lower net benefit if its travel cost exceeds its revenue or its service prevents a more profitable one. The contest therefore allows unserved requests and idle taxis~\cite{soict}. A route is feasible for one taxi, but routes on different taxis may conflict by serving the same request. We therefore separate per-taxi route construction from fleet-wide route selection.

The implementation connects these two levels through retained feasible routes. If enumeration finishes, set packing and a valid bound may establish optimality. If it stops early, the routes already found provide starting solutions and candidates for later recombination. ALNS uses adaptive destroy and repair~\cite{ropke2006}, while SISR removes related groups of requests before reinsertion~\cite{christiaens2020}. Both update a bounded archive of feasible routes. Route recombination within ALNS also has precedent~\cite{friedrich2022}.

\section{Event model}
A passenger event enters at pickup and exits at drop-off. It starts within the passenger's pickup window and lasts $2S_i+t(P_i,D_i)$: pickup service, direct travel, then drop-off service. There is no passenger delivery window. A parcel has separate pickup and delivery events, each at one vertex, with its own window and duration $S_i$. Pickup adds weight $w_i$ and delivery removes it. A parcel is delivered after its pickup on the same taxi, the parcel load stays in $[0,Q_k]$, and a selected route delivers every parcel it picks up. Passengers do not change this load.

For event $j$, let $u_j,v_j$ be its entry and exit vertices, $[e_j,\ell_j]$ its start window, and $h_j$ its duration. With travel times $t$, start vertex $v_0=O_k$, and $C_0=0$, the earliest schedule is
\begin{equation}
  B_j=\max\{e_j,C_{j-1}+t(v_{j-1},u_j)\},\qquad
  C_j=B_j+h_j . \label{eq:schedule}
\end{equation}
Waiting is allowed. For a valid window, $B_j\le\ell_j$ is equivalent to arriving no later than $\ell_j$. Let $T_i$ be the revenue for serving request $i$. For route $r$ of taxi $k$, let $A_{kr}$ be its served requests and $(a_0,\ldots,a_m)$ its expanded vertex sequence, including $a_0=O_k$ and both stops of each passenger. The route benefit is
\begin{equation}
  p_{kr}=\sum_{i\in A_{kr}}T_i-\sum_{j=1}^{m}c(a_{j-1},a_j).
  \label{eq:benefit}
\end{equation}
Costs and revenues are integers, so benefits are integers. The cost sum includes the initial leg and every direct passenger leg, but no return leg.

\section{Construction and route enumeration}
Within 0.5 seconds the solver builds a plan by positive-gain insertions in decreasing revenue order, where gain is revenue minus added travel cost. The insertion evaluator tests one position for a passenger or an ordered pair for a parcel, using cached times and loads to check the link to the unchanged suffix.

\begin{algblock}{1}{Default solver workflow ($R$ requests, $K$ taxis)}
\algstep{1}{0}{Start idle. Go to step 7 if $R=0$, $K=0$, every revenue is zero, or time expires. Otherwise build a greedy incumbent.}
\algstep{2}{0}{\textbf{if} $R\le10$ and $K\le12$ \textbf{then}}
\algstep{3}{1}{Enumerate by taxi and archive positive routes. If complete, combine disjoint masks by compatible per-taxi maxima or subset DP.}
\algstep{4}{0}{\textbf{else if} $R\le512$, $K\le63$, and the bound arithmetic is safe \textbf{then}}
\algstep{5}{1}{Enumerate and select compatible routes. Only a complete pool supports a global certificate; partial pools still supply feasible plans and archived routes.}
\algstep{6}{0}{If no proof is found, use ALNS before $0.25D$ if time remains. Then continue with string removals (Section~6), retaining the best feasible plan and the route archive.}
\algstep{7}{0}{Validate the best plan, expand passenger events, and output routes and benefit.}
\end{algblock}

Depth-first enumeration appends feasible pickups and deliveries, retaining the best ordering for each taxi and completed request set. In the small exact routine, a prefix dominates another with the same picked and delivered masks and last event if it finishes no later with at least as much benefit: it can wait to match the other's schedule. Subset DP combines routes with disjoint request masks. Each taxi may also remain idle with benefit zero.

Sparse enumeration uses shortest-path times as lower bounds, even for nonmetric input matrices, while actual routes use the original arcs. It prunes a prefix when an onboard parcel cannot meet its deadline. Since arc costs are nonnegative, current benefit plus remaining revenues bounds any completion; a nonpositive bound cannot beat idleness. For one taxi, a feasible subset route dominates a feasible superset route if its benefit is no lower. This dominance does not assume that deleting stops preserves feasibility.

Sparse search requires $\sum_i T_i\le\lfloor(2^{63}-1)/2^{22}\rfloor$. The internal deadline is $D=294.85$ seconds. The initial sparse-search allocation is 12 seconds, or 120 seconds if $R>256$ or $K>24$. With complete enumeration on a large instance, clique-based optimization may continue beyond that allocation, subject to the global clock. A generation deadline or size cap (250,000 columns overall or 30,000 masks per taxi) leaves the pool incomplete.

\section{Route selection and bounds}
For each taxi $k$, let $\mathcal R_k$ be its retained nonempty routes. Selecting route $r$ is represented by $x_{kr}=1$. The master maximizes
\begin{equation}
  \begin{aligned}
  \max\quad &\sum_k\sum_{r\in\mathcal R_k}p_{kr}x_{kr}\\
  \text{subject to}\quad
  &\sum_{r\in\mathcal R_k}x_{kr}\le1 \quad(\text{each taxi }k),\qquad
    \sum_{k,r:\,i\in A_{kr}}x_{kr}\le1 \quad(\text{each request }i),\\
  &x_{kr}\in\{0,1\} \quad(\text{each taxi-route choice}).
  \end{aligned}
  \label{eq:master}
\end{equation}
Complete enumeration retains a best feasible route for each taxi and served-request set, except choices removed by safe dominance. Its master then has the original optimum. A partial pool can improve an incumbent, but its upper bounds apply only to the restricted master.

The sparse master assigns a nonnegative price $\lambda_i$ to each request. Since any selected plan serves a request at most once, the sum of these prices and the best reduced benefit of each taxi yields an upper bound on the \emph{retained-route master}. Define $d_{kr}=p_{kr}-\sum_{i\in A_{kr}}\lambda_i$ and $m_k=\max(0,\max_{r\in\mathcal R_k}d_{kr})$, where the maximum is zero if no route exists. Thus $U(\lambda)=\sum_i\lambda_i+\sum_km_k$. If taxi $k$ must take route $r$, replace $m_k$ with $d_{kr}$.

\needspace{3\baselineskip}
Since benefits are integral, the choice cannot improve incumbent $b$ when $U(\lambda)-m_k+d_{kr}<b+1$. Projected subgradient updates refine request prices, and branch and bound uses these bounds. They are global only when route enumeration is complete.

Two route choices conflict if they use the same taxi or share a request. A conflict clique $C$ contains pairwise incompatible choices, so at most one can be selected: $\sum_{(k,r)\in C}x_{kr}\le1$. The solver adds violated clique inequalities to strengthen the linear relaxation. An in-house primal simplex with warm starts supplies fractional solutions, from whose positive support the solver forms candidate cliques and searches for improved feasible selections.

To evaluate the bound in integer arithmetic, request prices $\beta_i$ and clique prices $\gamma_C$ are rounded to nonnegative integers at scale $B=1024$. Each taxi price $\alpha_k$ is then recomputed as the largest of zero and $Bp_{kr}-\sum_{i\in A_{kr}}\beta_i-\sum_{C\ni(k,r)}\gamma_C$ over its routes. Every retained choice is then covered, so $\lfloor(\sum_k\alpha_k+\sum_i\beta_i+\sum_C\gamma_C)/B\rfloor$ bounds the integer fleet benefit even when the floating-point LP solution is approximate.

\section{Adaptive large neighborhood search}
ALNS first applies regret-2 repair to the incumbent for up to five seconds. Its iterations use the time left before elapsed time $0.25D$, about 74 seconds, if any. ALNS maintains a current plan separately from the best feasible plan. Let $g_s$ be the median request revenue floored at 1.

Standard repair retains all removed requests. When $R>120$, it adds revenue-ranked and random unassigned requests toward a target of 96 candidates. For $K>24$, the taxi shortlist favors proximity and affinity, with early, random, and former taxis also considered. Smaller request sets and periodic iterations scan all eligible taxis.

\subsection{Destroy operators}
Each destroy operator selects whole requests (Table~\ref{tab:destroy}), using a random served request as anchor when needed. Since a shortcut may violate a time window, shortened routes lose further whole requests until feasible, and all removed requests go to repair.

\begin{table}[H]
\centering\small
\caption{The seven destroy operators, in implementation order.}
\label{tab:destroy}
\begin{tabularx}{\linewidth}{@{}p{0.22\linewidth}X@{}}
\toprule
Operator & Removal rule\\
\midrule
Random & Sample served requests uniformly without replacement.\\
Related & Prefer small travel times from the anchor's pickup and drop-off to the corresponding vertices, and similar earliest pickup times. Penalize requests on other taxis.\\
Best removal gain & Rank by the net benefit gained from deleting a request. Score infeasible shortened routes at $-10g_s$ before adding ranking noise.\\
Route removal & Remove all requests on the anchor's taxi, then sample elsewhere if more removals are needed.\\
Parcel-biased related & Apply the related rule with an additional distance penalty for passenger requests.\\
Route segment & Pick a random event on the anchor's route. Prefer requests on that route whose last event is closest to that position.\\
Pickup deadline & Prefer requests whose latest pickup time is close to that of the anchor.\\
\bottomrule
\end{tabularx}
\end{table}

\subsection{Repair operators}
All eight operators reuse the Section~3 insertion evaluator. For each request, it caches feasible taxi moves until the route changes. Repair scores the best move per request, commits the highest-scoring request, and repeats. Affinity repair also adjusts taxi selection before scoring requests.

In Table~\ref{tab:repair}, $g$ is insertion gain, $\delta$ is estimated added delay, and $g_t$ is the median of $t(P_i,D_i)+2S_i$, floored at 1. The learned affinity $\theta_{ik}$ approaches 1 when request $i$ uses taxi $k$ in the reference plan, and 0 otherwise. For regret, $g_1=g$ and $g_j$ is the $j$th best taxi gain, with missing or nonpositive alternatives set to zero. For $K>24$, exploratory repair adds the taxi of each committed move to all shortlists.

\begin{table}[H]
\centering\small
\caption{The eight repair operators, in implementation order. Except for exploratory repair, all require a positive gain. Jitter is uniform over $[-0.25g_s,0.25g_s]$.}
\label{tab:repair}
\begin{tabularx}{\linewidth}{@{}p{0.22\linewidth}X@{}}
\toprule
Operator & Selection rule\\
\midrule
Greedy & Maximize $g$.\\
Regret-2 & Maximize $g+0.7(g-\max(0,g_2))$.\\
Regret-3 & Maximize $g+0.7\sum_{j=2}^{3}(g-\max(0,g_j))$.\\
Noisy greedy & Maximize $g$ plus jitter.\\
Affinity & Maximize $g+0.15g_s\log(\max(0.02,\theta_{ik}))$ over the positive-gain options when choosing both the taxi and the request.\\
Exploratory & Maximize $g$ plus jitter. Allow feasible $g\le0$ if the loss does not exceed $g_s$ plus unassigned candidate revenue. The count so far must be below eight if the current benefit is nonpositive, or below two otherwise.\\
Delay ratio & Maximize $g/(1+0.45\delta/g_t)$.\\
Delay penalty & Maximize $g-0.20g_s\delta/g_t$.\\
\bottomrule
\end{tabularx}
\end{table}

\subsection{Search control and route recombination}
The archive keeps the better of routes with the same taxi and request set, storing only positive-benefit routes. Its per-taxi capacity is $\max(16,\min(160,\lfloor 12000/K\rfloor))$. Recombination either searches compatible routes for up to 12 taxis while fixing the others, or anneals over archived choices for the whole fleet, removing conflicts and greedily refilling affected taxis. Neither variant supplies a global bound.

\begin{table}[H]
\centering\small
\caption{Default ALNS controls. Times refer to elapsed wall time.}
\label{tab:controls}
\begin{tabularx}{\linewidth}{@{}p{0.18\linewidth}X@{}}
\toprule
Control & Trigger and action\\
\midrule
Local search & Every third iteration and after recombination, if time remains. Try event relocation and reversal, bounded dynamic programming on blocks of at most 11 events, single-request reinsertion, and pair removal followed by reinsertion in either request order. Exchange tails only at cuts with no parcel on board. Keep feasible improvements.\\
Weights & Sample destroy and repair separately in proportion to their weights. Every 40 iterations update used weights as $w\leftarrow\max(0.1,0.8w+0.2\bar r)$, where $\bar r$ is mean reward. Rewards are 12 for a new best, 5 for a current-plan improvement, 1 for other accepted trials, and 0.1 for rejection.\\
Acceptance & Accept $\Delta\ge0$. For loss $\Delta<0$ accept with probability $\exp(\max(-700,\Delta/T))$. Use $T=\max(0.02,0.10g_s\,0.015^\phi)$, with $\phi$ the fractional part of $\tau/(0.22D)$ at elapsed time $\tau$.\\
Restart & Every 30 iterations, test whether the last best improvement was more than $\max(1,0.12D)$ seconds ago. Restart from the best plan with probability 0.7, otherwise repair an empty plan.\\
Recombination & First call about 4 seconds after initial repair, then about 5 seconds between calls. Spend at most 1.2 seconds on restricted or fleet-wide archive recombination.\\
\bottomrule
\end{tabularx}
\end{table}

\needspace{6\baselineskip}
\section{String removals on the remaining budget}
If exact search has not certified optimality, SISR is scheduled to start at elapsed time $0.25D$, or later if earlier phases overrun that point. Unlike a single-request move, removing several nearby requests can change multiple insertion positions before reconstruction. SISR therefore explores such removals while keeping the best feasible plan separate from its current search state.

For requests $a,b$, define relatedness by $\rho(a,b)=\min\{t(P_a,P_b)+t(D_a,D_b),\,t(P_b,P_a)+t(D_b,D_a)\}$. A string is a consecutive run of whole requests in pickup order on one route. Removing a request deletes all its events, so a parcel's pickup and delivery cannot be split.

\needspace{5\baselineskip}
Let $\bar n$ be the mean number of served requests per nonempty route and $\ell_{\max}=\min(10,\bar n)$. A ruin step draws a served seed and $k_s=\lfloor1+u\max(0,40/(1+\ell_{\max})-1)\rfloor$, with $u$ uniform on $[0,1)$. These are the SISR defaults $\bar c=L_{\max}=10$. It removes strings of up to $\lceil\ell_{\max}\rceil$ requests from at most $k_s$ distinct taxis near the seed. With probability 0.5, a split-string variant samples a longer window and retains a consecutive block within it. The parameter $\beta=0.01$ governs this retained block's length.

After a removal, the solver checks each modified route. If feasibility is lost, it removes the whole request containing the first violating event and repeats. Routes with negative benefit are emptied. Reconstruction tries the removed requests and at most five unserved neighbors in random, revenue, or proximity order. It considers positive-gain insertions across taxis and skips each improving position with probability 0.01 to diversify the search. With probability 0.25, the solver instead considers inserting an unserved request directly or exchanging it for one of up to 12 nearby served requests. A trial follows simulated-annealing acceptance with $T=T_0(T_f/T_0)^{\pi}$, where $T_0=0.3g_s$, $T_f=0.01g_s$ and $\pi$ is elapsed phase time as a fraction of the available phase budget.

Archived routes are recombined across the fleet when $120<R\le512$ and $K\ge8$, and otherwise by the restricted search of Section~5.3. Taxi depots and capacities differ, so reassigning an unchanged route to another taxi can reduce initial travel cost. For fixed event orders, route $i$ is eligible for taxi $k$ if its peak parcel load fits $Q_k$ and travel from depot $O_k$ meets the first event's latest feasible start. The Hungarian method~\cite{kuhn1955} minimizes depot-leg cost over eligible assignments. The solver accepts a strict benefit improvement only after checking every reassigned route.

\begin{algblock}{2}{String removals with recombination and reassignment}
\algstep{1}{0}{Set the current plan $x$ to the best feasible plan $x^*$ and sort each request's neighbors by $\rho$.}
\algstep{2}{0}{\textbf{while} elapsed time is below $D$ \textbf{do}}
\algstep{3}{1}{Periodically try minimum-cost reassignment of the fixed routes in $x^*$. If benefit improves, update $x^*$ and restart $x$ from it.}
\algstep{4}{1}{Every 10 seconds, recombine archived routes within a one-second budget. Update $x^*$ on improvement. Adopt a recombined plan as $x$ only if it improves the current plan and produces a new best.}
\algstep{5}{1}{Copy $x$ into trial $x'$. With probability 0.25, try insertion or exchange. Otherwise remove request strings from $x'$ and reconstruct.}
\algstep{6}{1}{If $x'$ beats $x^*$, set $x^*$ to $x'$. Accept $x'$ as $x$ under temperature $T$. Archive the changed routes after every eighth acceptance.}
\algstep{7}{0}{\textbf{end while}. Validate and return $x^*$.}
\end{algblock}

\section{Conclusion}
The solver separates route-level feasibility from competition for requests across taxis. With complete enumeration, equality between a valid upper bound and a feasible benefit certifies optimality. When enumeration stops early, ALNS and SISR continue from feasible plans while archive recombination and fixed-route taxi reassignment reuse routes already found. These phases search for better benefit under the deadline, but their improvements are not optimality certificates.

\end{document}